\documentclass[11pt]{amsart}

\usepackage{amsmath, amssymb, amsthm}
\usepackage{xcolor}
\usepackage[expansion=false]{microtype}
\calclayout
\usepackage{enumitem}
\usepackage{xurl}
\usepackage{hyperref}
\hypersetup{pdftitle={Lines, Cubic Forms and the Codegree of Legendrian Varieties},
  pdfauthor={Yun-Gang Ye},
  pdfsubject={December 8, 2026},
  pdfkeywords={Legendrian variety, codegree, lines, cubic form, polar map, apparent double points, subadjoint variety, Segre cubic, Severi variety}}

\newtheorem{theorem}{Theorem}[section]
\newtheorem{proposition}[theorem]{Proposition}
\newtheorem{lemma}[theorem]{Lemma}
\newtheorem{corollary}[theorem]{Corollary}
\theoremstyle{definition}
\newtheorem{remark}[theorem]{Remark}

\newcommand{\CC}{\mathbb{C}}
\newcommand{\PP}{\mathbb{P}}
\newcommand{\OO}{\mathcal{O}}
\newcommand{\codeg}{\operatorname{codeg}}
\newcommand{\Hess}{\operatorname{Hess}}
\newcommand{\adp}{\operatorname{adp}}

\title[Lines, cubic forms and the codegree of Legendrian varieties]
{Lines, Cubic Forms and the Codegree\\ of Legendrian Varieties}

\author{Yun-Gang Ye}
\address{Associate Research Professor, Duke University, NC 27705, USA}
\email{david.ye@duke.edu}
\date{December 8, 2026}

\begin{document}

\begin{abstract}
The lines through a general point of a Legendrian variety $X\subset\PP^{2n+1}$ have as directions the common zeros of the partial derivatives of a cubic
form $F$. For the subadjoint varieties of $\mathfrak f_{4},\mathfrak e_{6},\mathfrak e_{7},\mathfrak e_{8}$, which come from Wolf spaces, these lines form the four Severi
varieties. We show how strongly the lines constrain the codegree of $X$, the degree of its dual variety. If $X$ is irreducible and not covered by lines, its codegree
is at least $3\cdot2^{n}-2$, exponentially large in the dimension. At the other extreme, the smallest codegree of a smooth, irreducible $X$ other than a linear space
is four; when $F$ is irreducible, it is attained exactly when the lines form a Severi variety. The key is the polar map $[\nabla F]$, of degree $\delta$. For the
osculating model $X_{F}$ of $X$, we prove that the number of apparent double points is $\delta$ and the codegree is $6\delta-2+2\varepsilon$, where $\varepsilon\ge0$ is an
invariant of the multiplicative Legendre transform of $F$. As applications, we recover, through cubic forms, the author's recent classification of smooth Legendrian
varieties of codegree four. We also obtain from the Segre cubic a Legendrian variety with rational singularities that violates the inequality between codegree and
apparent double points satisfied by smooth ones.
\end{abstract}
\maketitle

\section{Introduction}
\label{sec:intro}

This paper began with the question of how Legendrian varieties are related to Severi varieties. At a general point $p$, a Legendrian variety $X$ carries an
intrinsic cubic form $F_{p}$, its third fundamental form, whose partial derivatives span the second fundamental form \cite{Ye93c}, \cite[\S3]{LM07}. The common
zeros of these derivatives are the directions of the lines of $X$ through $p$ \cite[Thm.~16]{LM07}. For the subadjoint varieties of $\mathfrak f_{4}$, $\mathfrak e_{6}$, $\mathfrak e_{7}$
and $\mathfrak e_{8}$ these lines form the four Severi varieties \cite{Ye93a}, \cite[\S1.1]{LM01}. Subadjoint varieties come from the adjoint varieties, the twistor
spaces of the Wolf spaces, and Landsberg and Manivel suggested that the LeBrun--Salamon conjecture could be derived from Zak's classification of Severi varieties
\cite[\S3]{LM07}. In \cite{YeCQ} we classified the Legendrian varieties whose dual variety is a quartic hypersurface. Here we ask what the lines of $X$, and its
cubic form, say about the degree of the dual variety in general.

We work over $\CC$. Let $V$ be a symplectic vector space of dimension $2n+2$. A Legendrian variety $X\subset\PP(V)=\PP^{2n+1}$ is a subvariety of
pure dimension $n$ whose embedded tangent spaces $\hat T_{p}\hat X\subset V$ at smooth points are Lagrangian. Its \emph{codegree} is
$\codeg X=\deg X^{*}$, the degree of its dual variety, and $\adp(X)$, its \emph{number of apparent double points}, is the number of secant lines of
$X$ through a general point of $\PP^{2n+1}$, when this number is finite and positive. The \emph{subadjoint varieties} are the varieties of tangent
directions of the lines through a point of the adjoint varieties of the simple Lie algebras not of type $A$ or $C$. They are smooth Legendrian
varieties with codegree four and one apparent double point. In \cite{YeCQ} we proved that
\begin{equation}
\label{eq:CQ}
\codeg X\ge4\quad\text{and, if $X$ is smooth,}\quad\codeg X\le4\adp(X)
\end{equation}
for every irreducible Legendrian variety $X$, possibly singular and not a linear space, whose dual variety is a hypersurface, as it always is for
smooth $X$. Moreover $\codeg X=4$ only for the subadjoint varieties. For smooth $X$ this is equivalent to $\adp(X)=1$.

Our first result says that a Legendrian variety that is not covered by lines has large codegree.

\begin{theorem}
\label{thm:lines}
Let $X\subset\PP^{2n+1}$, $n\ge1$, be an irreducible Legendrian variety that is not covered by lines. Then $X^{*}$ is a hypersurface and
$\codeg X\ge3\cdot2^{n}-2$. If moreover $X$ is smooth and $n\ge2$, then $\adp(X)\ge3\cdot2^{n-2}$.
\end{theorem}

In other words, an irreducible Legendrian variety of codegree less than $3\cdot2^{n}-2$ is covered by lines. For example, the codegree of a smooth, irreducible
Legendrian surface other than a plane is four or at least twelve (\S\ref{sec:bounds}).

At the other extreme is codegree four. A \emph{Severi variety} is a smooth, irreducible, nondegenerate variety in $\PP^{N}$ of dimension $\frac23(N-2)$ whose secant
variety is not $\PP^{N}$. By Zak's theorem \cite[Ch.~IV]{Zak93} there are four of them, $v_{2}(\PP^{2})$, $\PP^{2}\times\PP^{2}$, $\mathrm{Gr}(2,6)$ and $\mathbb O\PP^{2}$, in
$\PP^{5}$, $\PP^{8}$, $\PP^{14}$ and $\PP^{26}$.

\begin{theorem}
\label{thm:severi}
Let $X\subset\PP^{2n+1}$ be a smooth, irreducible Legendrian variety, not a linear space, and let $p\in X$ be a general point. The following are equivalent:
\begin{enumerate}
\item $\codeg X=4$, and the cubic form $F_{p}$ is irreducible;
\item the tangent directions of the lines of $X$ through $p$ form a Severi variety in $\PP(T_{p}X)$;
\item $X$ is the subadjoint variety of $\mathfrak f_{4}$, $\mathfrak e_{6}$, $\mathfrak e_{7}$ or $\mathfrak e_{8}$.
\end{enumerate}
\end{theorem}

Both results come from the Legendrian varieties defined by a cubic form. Let $F$ be a cubic form on $W=\CC^{n}$, $n\ge1$. We write $\Hess F(x)$ for its Hessian
matrix at $x$, and $\Hess F\ne0$ when the determinant of this matrix is not identically zero, which we assume. Let
\[
X_{F}=\overline{\{[1:x:\nabla F(x):-F(x)]:x\in W\}}\subset\PP(\CC\oplus W\oplus W^{*}\oplus\CC)=\PP^{2n+1}.
\]
This is a Legendrian variety, studied by Landsberg and Manivel \cite[\S4.3]{LM07}; the analogous varieties for a polynomial of
any degree are Euler-symmetric varieties in the sense of Fu and Hwang \cite{FH20}, and were studied by Ding and Luo \cite{DL24}. If $X$ is an irreducible
Legendrian variety whose dual variety is a hypersurface, then its cubic form $F=F_{p}$ at a general point $p$ has $\Hess F\ne0$, and a weighted dilation
centred at $p$ degenerates $X$ to a variety that has $X_{F}$ as a component \cite[\S2.3, Lemma~2.2]{YeCQ}. The variety $X_{F}$ is smooth on the chart $\{a\ne0\}$, where $a$ is the first coordinate, and it
contains the point at infinity $p_{\infty}=[0:0:0:1]$.

Two classical objects are attached to $F$. The first is the \emph{polar map} $[\nabla F]\colon\PP(W)\dashrightarrow\PP(W^{*})$. It is dominant, since
$\Hess F\ne0$; let $\delta=\delta(F)\ge1$ be its degree. The form $F$ is \emph{homaloidal} if $\delta=1$. The second is the \emph{multiplicative
Legendre transform} $f_{*}$ of Etingof, Kazhdan and Polishchuk (EKP) \cite[\S3.3]{EKP}, the function on $W^{*}$ defined by
\[
f_{*}\big(\nabla F(x)/F(x)\big)=1/F(x),
\]
which is homogeneous of degree three and in general multivalued. We shall see that $f_{*}$ is algebraic of degree $\delta$ over $\CC(W^{*})$
(Lemma~\ref{lem:fibres}). Let $\varepsilon=\varepsilon(F)\ge0$ be the degree of the leading coefficient $\Phi_{\delta}$ of its primitive irreducible
equation
\[
\Phi(\vartheta,f_{*})=\Phi_{\delta}(\vartheta)f_{*}^{\delta}+\dots+\Phi_{0}(\vartheta)=0,\qquad\Phi_{i}\in\CC[W^{*}].
\]
So $\varepsilon=0$ if and only if $f_{*}$ is integral over $\CC[W^{*}]$, and $f_{*}$ is a cubic form if and only if $\delta=1$ and $\varepsilon=0$.

\begin{theorem}
\label{thm:invariants}
Let $F$ be a cubic form with $\Hess F\ne0$. Then
\[
\adp(X_{F})=\delta,\qquad\codeg X_{F}=6\delta-2+2\varepsilon .
\]
\end{theorem}

In \cite[Prop.~3.4]{YeCQ} the codegree is expressed through the degree and the leading coefficient of an auxiliary polynomial; new here are the first
formula, and that these two are given by $\delta$ and $\varepsilon$. In particular $\codeg X_{F}\ge6\adp(X_{F})-2$, a lower bound, while the second inequality of \eqref{eq:CQ} is an upper bound for smooth varieties. The two are compatible only
when $\delta=1$ and $\varepsilon=0$.

\begin{corollary}
\label{cor:tfae}
Let $F$ be a cubic form with $\Hess F\ne0$. The following are equivalent:
\begin{enumerate}
\item $\codeg X_{F}\le4\adp(X_{F})$;
\item $\codeg X_{F}=4$;
\item the multiplicative Legendre transform $f_{*}$ is a cubic form;
\item up to a linear change of variables and a scalar, $F$ is the norm of a semisimple cubic Jordan algebra;
\item $X_{F}$ is a subadjoint variety;
\item $X_{F}$ is smooth;
\item $X_{F}$ is smooth at $p_{\infty}$.
\end{enumerate}
\end{corollary}

The equivalence of (3) and (4) is the theorem of Etingof, Kazhdan and Polishchuk \cite[Thm.~3.10]{EKP}, with the proof of Chaput and Sabatino
\cite{CS} for irreducible $F$, and that of (2) and (3) is \cite[Cor.~3.5]{YeCQ}. That (6) implies (4) and (5) is due to Landsberg and Manivel
\cite[Cor.~26]{LM07}, and that (7) implies (3) to Ding and Luo, for polynomials of any degree \cite[Prop.~2.9, Remark~3.7]{DL24}. Their results
are about smooth $X_{F}$. Here smoothness of $X_{F}$ is not known in advance, but follows from codegree four (Proposition~\ref{prop:homog}); the relation
of their work to this paper is explained in Remark~\ref{rem:DL}. Norms of semisimple cubic Jordan algebras are listed in Lemma~\ref{lem:EKP}. What is new is condition~(1), and with it a numerical proof that (6) implies (2): if $X_{F}$ is smooth,
\eqref{eq:CQ} and Theorem~\ref{thm:invariants} give $6\delta-2+2\varepsilon\le4\delta$, so $\delta=1$ and $\varepsilon=0$.

Corollary~\ref{cor:tfae} shows that smoothness in the second inequality of \eqref{eq:CQ} cannot be dropped; the simplest example is the surface $X_{F}$
for $F=x_{1}^{3}+x_{2}^{3}$, which is not normal (Remark~\ref{rem:examples}(2)). The inequality fails even for Legendrian varieties with rational singularities.

\begin{theorem}
\label{thm:segre}
Let $F$ be the Segre cubic, the restriction of $x_{0}^{3}+\dots+x_{5}^{3}$ to the hyperplane $x_{0}+\dots+x_{5}=0$. Then $X_{F}\subset\PP^{11}$ is a
singular Legendrian variety of dimension five with rational singularities; in particular it is normal and Cohen--Macaulay. Moreover $\adp(X_{F})=6$ and
$\codeg X_{F}=34>24=4\adp(X_{F})$.
\end{theorem}

So in Corollary~\ref{cor:tfae} smoothness cannot be replaced by normality, or by rational singularities.

Since $\codeg X_{F}\le\codeg X$ for the cubic form $F$ of $X$ at a general point \cite[Prop.~3.3]{YeCQ}, Theorem~\ref{thm:invariants} also gives
information on other Legendrian varieties.

\begin{corollary}
\label{cor:bound}
Let $X\subset\PP^{2n+1}$ be an irreducible Legendrian variety whose dual variety is a hypersurface, and let $\delta$ be the degree of the polar map of
its cubic form at a general point. Then $\codeg X\ge6\delta-2$. If $X$ is smooth, then $2\adp(X)\ge3\delta-1$.
\end{corollary}

The lines of $X$ lower $\delta$: it is at most $2^{n-1}$, with equality if and only if no line of $X$ passes through a general point (Remark~\ref{rem:lines}). This gives
Theorem~\ref{thm:lines}.

The last application is a second proof of the classification of smooth Legendrian varieties of codegree four. The proof in \cite{YeCQ} builds a
Freudenthal triple system from the quartic equation of the dual variety. The proof here looks at the same problem from a different angle, through the cubic
form of $X$; it was outlined in \cite[Remark~4.8]{YeCQ}.

\begin{theorem}[{\cite[Theorem~1(a)]{YeCQ}}]
\label{thm:main}
Let $X\subset\PP^{2n+1}$, $n\ge1$, be a smooth, irreducible Legendrian variety that is not a linear space. Then $\codeg X\ge4$, with equality if and only
if $X$ is a subadjoint variety.
\end{theorem}

The result of \cite{YeCQ} is stronger, as it does not assume that $X$ is smooth. By \cite[Theorem~1(b)]{YeCQ}, the conclusion of Theorem~\ref{thm:main} holds
for every irreducible Legendrian variety, possibly singular and not a linear space, whose dual variety is a hypersurface, a condition that smooth $X$ satisfy
automatically; in particular, codegree four implies that $X$ is smooth. The proof given here needs smoothness from the start, because it ends with Hwang's
recognition theorem \cite{Hwa24}.

\emph{Organization.} Section~\ref{sec:charts} collects the symmetries of $X_{F}$. Section~\ref{sec:invariants} proves Theorem~\ref{thm:invariants},
Corollary~\ref{cor:bound} and Theorem~\ref{thm:lines}, Section~\ref{sec:smooth} proves Corollary~\ref{cor:tfae} and Theorem~\ref{thm:severi}, and Section~\ref{sec:segre} treats the Segre cubic.
Section~\ref{sec:second} proves Theorem~\ref{thm:main}. From \cite{YeCQ} we use the description of the dual variety of $X_{F}$
(quoted in \S\ref{sec:codegree} with a sketch of the proof), its Lemma~2.2, the semicontinuity of the codegree and, for the second halves of
Corollary~\ref{cor:bound} and Theorem~\ref{thm:lines} and the numerical proof above, the second inequality of \eqref{eq:CQ}; the computation of $\adp(X_{F})$, the rationality of
the singularities of $X_{F}$ for the Segre cubic, and the equivalence of (3)--(7) in Corollary~\ref{cor:tfae} use only standard background from \cite{YeCQ}.

\emph{How AI is used in this paper.} The questions and the direction of the research come from the author, and are based on his original ideas in the unpublished
manuscripts of 1993 \cite{Ye93a,Ye93c} and in \cite{YeCQ}. Claude Opus~5.5 (Anthropic) supported the author interactively in carrying them out: in developing and
checking the results, in computations, and in drafting the paper. The final version was also reviewed independently by ChatGPT (\mbox{GPT-6}, \mbox{OpenAI}). The
author takes full responsibility for the content, including any errors.

\section{Symmetries and the point at infinity}
\label{sec:charts}

Write $V=\CC e_{a}\oplus W\oplus W^{*}\oplus\CC e_{\beta}$ and $P=(a,z,\zeta,\beta)$, with the symplectic form
\[
\omega(P,P')=a\beta'-\beta a'+\langle z,\zeta'\rangle-\langle\zeta,z'\rangle ,
\]
and put $\hat\jmath_{F}(x)=(1,x,\nabla F(x),-F(x))$, $\jmath_{F}(x)=[\hat\jmath_{F}(x)]$. More generally, the \emph{$1$-graph} of a holomorphic function
$f$ on an open subset of $W$ is the image of $\hat\jmath_{f}(x)=(1,x,\nabla f(x),2f(x)-\langle x,\nabla f(x)\rangle)$. It is Legendrian, and every
Legendrian submanifold near $p=[e_{a}]$ with embedded tangent space $\CC e_{a}\oplus W$ at $p$ is the $1$-graph of a unique $f$ vanishing to order
three at $0$ \cite[\S2.2]{YeCQ}. Since $\Hess F\ne0$, $F$ is not a cone, that is, its partial derivatives are linearly independent; so $X_{F}$ is
linearly nondegenerate.

Two groups of linear automorphisms of $X_{F}$ will be used, the dilations and the translations, and a symplectic map $J$ that in general does not preserve
$X_{F}$.
\begin{itemize}[leftmargin=2em]
\item \emph{Dilations.} For $t\in\CC^{*}$ let $g_{t}=\mathrm{diag}(1,t^{-1},t^{-2},t^{-3})$ on $\CC e_{a}\oplus W\oplus W^{*}\oplus\CC e_{\beta}$. Then
$g_{t}$ preserves $\omega$ up to a scalar and maps the $1$-graph of $f$ to that of $t^{-3}f(tx)$. In particular $g_{t}\hat\jmath_{F}(tx)=
\hat\jmath_{F}(x)$, and $g_{t}X_{F}=X_{F}$.
\item \emph{Translations.} For $w\in W$ the symplectic map
\begin{multline*}
T_{w}(a,z,\zeta,\beta)=\big(a,\ z+aw,\ \zeta+\Hess F(w)z+a\nabla F(w),\\
\beta-\langle\zeta,w\rangle-\langle z,\nabla F(w)\rangle-aF(w)\big)
\end{multline*}
satisfies $T_{w}\hat\jmath_{F}(x)=\hat\jmath_{F}(x+w)$; so $T_{w}X_{F}=X_{F}$, and $T_{w}p_{\infty}=p_{\infty}$.
\item \emph{The involution.} Identify $W^{*}$ with $W$ by a choice of coordinates and put $J(a,z,\zeta,\beta)=(-\beta,\zeta,-z,a)$. Then $J$ is
symplectic, $J^{2}=-1$, $J$ exchanges $p=[e_{a}]$ and $p_{\infty}=[e_{\beta}]$, and $Jg_{t}J^{-1}=t^{-3}g_{t}^{-1}$. Moreover
\begin{equation}
\label{eq:J}
J\hat\jmath_{F}(x)=\big(F,\nabla F,-x,1\big)=F(x)\cdot\Big(1,\ \frac{\nabla F(x)}{F(x)},\ -\frac{x}{F(x)},\ \frac1{F(x)}\Big).
\end{equation}
This has the following meaning. The variety $X_{F}$ is the projectivized graph of the differential of the function $F(x)/t$ on $W\oplus\CC$, and up to
signs $J$ is the exchange of base and fibre, that is, the Legendre transform; EKP observe that the Legendre transform of $F(x)/t$ is
$-f_{*}(\xi)/\tau$ \cite[\S3.5, Cor.~3.18]{EKP}.
\end{itemize}

\begin{lemma}
\label{lem:pinf}
Every nonempty closed subset of $X_{F}$ that is stable under the dilations and the translations contains $p_{\infty}$. In particular $X_{F}$ is smooth,
is normal, or has rational singularities, if and only if this holds at $p_{\infty}$.
\end{lemma}

\begin{proof}
Let $[y]$, $y=(a,z,\zeta,\beta)\ne0$, be a point of such a subset. The last coordinate of $T_{w}y$ is a polynomial in $w$ with homogeneous parts $\beta$,
$-\langle\zeta,w\rangle$, $-\langle z,\nabla F(w)\rangle$ and $-aF(w)$. They are not all zero, as $F$ is not a cone. So for some $w$ the last coordinate
$\beta'$ of $T_{w}y=(a',z',\zeta',\beta')$ is nonzero, and $t^{3}g_{t}T_{w}y=(t^{3}a',t^{2}z',t\zeta',\beta')$ tends to $\beta'e_{\beta}$ as $t\to0$. The
loci where $X_{F}$ is not smooth, is not normal, or does not have rational singularities are closed and stable under all automorphisms. For the last one,
let $\rho$ be a resolution of $X_{F}$; the locus is the union of the supports of the coherent sheaves $\rho_{*}\OO/\OO_{X_{F}}$ and $R^{i}\rho_{*}\OO$, $i>0$, and
does not depend on $\rho$.
\end{proof}

That smoothness of $X_{F}$ depends only on $p_{\infty}$ is remarked in \cite[Remark~3.7]{DL24}. By \eqref{eq:J}, the affine variety
$X_{F}\cap\{\beta\ne0\}$, a neighbourhood of $p_{\infty}$, has the coordinate ring
\begin{equation}
\label{eq:RF}
R_{F}=\CC[\theta_{1},\dots,\theta_{n},s_{1},\dots,s_{n}]\subset\CC(W),\qquad \theta_{i}=\frac{\partial_{i}F}{F},\quad s_{i}=\frac{x_{i}}{F};
\end{equation}
the remaining coordinate $1/F=\frac13\sum_{i}\theta_{i}s_{i}$ is redundant, by Euler's identity. The dilations give a grading with $\theta_{i}$ of weight
one and $s_{i}$ of weight two.

\section{Apparent double points and codegree}
\label{sec:invariants}

\subsection{Fibres of the polar map}

The polar map $[\nabla F]$ is the projectivization of the gradient map $\nabla F\colon W\to W^{*}$. The gradient map is homogeneous of degree two, so a
general fibre has two points $\pm v$ for each of the $\delta$ points in a fibre of the polar map.

\begin{lemma}
\label{lem:fibres}
For general $\vartheta\in W^{*}$ the fibre $\nabla F^{-1}(\vartheta)$ consists of $2\delta$ points $\pm v_{1},\dots,\pm v_{\delta}$, with
$F(v_{j})\ne0$, and the numbers $F(v_{1})^{2},\dots,F(v_{\delta})^{2}$ are pairwise distinct. They are the values at $\vartheta$ of the branches of
$f_{*}$. So $f_{*}$ is algebraic of degree $\delta$ over $\CC(W^{*})$.
\end{lemma}

\begin{proof}
For general $\vartheta$, $[\nabla F]^{-1}([\vartheta])$ consists of $\delta$ points of $\PP(W)$, and over each of them there are exactly two vectors
$\pm v$ with $\nabla F(v)=\vartheta$, as $\nabla F$ is homogeneous of degree two. The image of $\{F=0\}$ under $\nabla F$ is not dense, so
$F(v_{j})\ne0$. Near a general $\vartheta$ the $v_{j}$ are holomorphic functions of $\vartheta$. Differentiating Euler's identity
$3F(v_{j})=\langle\vartheta,v_{j}\rangle$ and using $dF(v_{j})=\langle\vartheta,dv_{j}\rangle$ gives
\begin{equation}
\label{eq:reflex}
2\,d\big(F(v_{j})\big)=\langle d\vartheta,v_{j}\rangle .
\end{equation}
So the function $\vartheta\mapsto F(v_{j}(\vartheta))$ determines $v_{j}$. If $F(v_{j})^{2}=F(v_{k})^{2}$ on an open set, then after a change of sign
$F(v_{j})=F(v_{k})$, hence $v_{j}=v_{k}$ and $j=k$. Finally, $f_{*}$ is homogeneous of degree three, so
$f_{*}(\nabla F(v))=F(v)^{3}f_{*}(\nabla F(v)/F(v))=F(v)^{2}$. As $W$ is irreducible, the monodromy permutes the $\delta$ pairs $\pm v_{j}$, hence the
$\delta$ distinct values of $f_{*}$, transitively.
\end{proof}

\subsection{Counting secant lines}

\begin{proof}[Proof of Theorem~\ref{thm:invariants}, first part]
The secant lines of $X_{F}$ joining a point of the $(n-1)$-dimensional set $X_{F}\cap\{a=0\}$ to a point of $X_{F}$ sweep a set of dimension at most
$2n$, and so do the tangent lines and, by the trisecant lemma \cite[Prop.~2.6]{CC02}, the secant lines that meet $X_{F}$ in more than two points. So the
secant lines through a general point $[P]$ correspond to the unordered pairs $\{(A,s),(B,t)\}$ with $s\ne t$ in $W$, $A,B\in\CC^{*}$ and
$A\hat\jmath_{F}(s)+B\hat\jmath_{F}(t)=P$. By scaling and a translation $T_{w}$ we may take $P=(1,0,\zeta,\beta)$, with $(\zeta,\beta)$ general. The
equations are
\begin{gather*}
A+B=1,\qquad As+Bt=0,\\
A\nabla F(s)+B\nabla F(t)=\zeta,\qquad AF(s)+BF(t)=-\beta .
\end{gather*}
Put $v=s-t$. The first two equations say that $s=Bv$ and $t=-Av$. With $\pi=AB$ and $D=A-B$, so that $D^{2}=1-4\pi$, the last two become
\[
\pi\,\nabla F(v)=\zeta,\qquad \pi D\,F(v)=\beta .
\]
By the first, $v=\lambda v_{j}$ for one of the $\delta$ pairs $\pm v_{j}$ over $\zeta$ in Lemma~\ref{lem:fibres}, with $\pi\lambda^{2}=1$. The second
becomes $D\lambda F(v_{j})=\beta$, and squaring gives
\[
(1-4\pi)\,F(v_{j})^{2}=\pi\beta^{2},\qquad\text{that is,}\qquad\pi=\frac{F(v_{j})^{2}}{\beta^{2}+4F(v_{j})^{2}} .
\]
So $j$ determines $\pi$, then $\lambda$ up to sign, and $D=\beta/(\lambda F(v_{j}))$, which satisfies $D^{2}=1-4\pi$. Changing the sign of $\lambda$
changes the signs of $v$ and $D$, that is, exchanges $(A,s)$ and $(B,t)$. So there is exactly one secant line for each $j=1,\dots,\delta$.
\end{proof}

\subsection{The degree of the dual variety}
\label{sec:codegree}

The symplectic form identifies the dual variety $X_{F}^{*}$ with the tangent variety $\tau(X_{F})$, the closure of the union of the embedded tangent
spaces. On the chart $a=1$, with $x=z$, put $\theta=\nabla F(x)-\zeta$ and $c=2F(x)-\langle\zeta,x\rangle-\beta$.

\begin{proposition}[{\cite[Prop.~3.2]{YeCQ}}]
\label{prop:cylinder}
In the coordinates $(x,\theta,c)$ the tangent variety of $X_{F}$ is the cylinder $\CC^{n}\times\Gamma$, where
$\Gamma\subset W^{*}\times\CC$ is the closure of $\{(\nabla F(v),-2F(v)):v\in W\}$, an irreducible hypersurface. Its reduced equation $G(\theta,c)$ is
even in $c$ and weighted homogeneous for the weights $(2,3)$ of $(\theta,c)$. If $e$ is its weighted degree, then $\codeg X_{F}=e-2$.
\end{proposition}

\begin{proof}[Sketch of proof]
A direct computation shows that the hyperplane $\omega(P,\cdot)$, $a(P)=1$, is tangent to $X_{F}$ at $\hat\jmath_{F}(x+v)$ if and only if
$\nabla F(v)=\theta$ and $-2F(v)=c$. Taking closures, we get the cylinder. Homogenizing, put $\Theta=\nabla F(z)-a\zeta$ and
$C=2F(z)-a\langle\zeta,z\rangle-a^{2}\beta$. Then $G(\Theta,C)$ is homogeneous of degree $e$, and the equation of $\tau(X_{F})$ is its quotient by the largest
power of $a$ that divides it. This power is $a^{2}$. Indeed, differentiating $G(\nabla F(v),-2F(v))=0$ and using $2\nabla F(v)=\Hess F(v)v$ gives
$\partial_{\theta}G=\partial_{c}G\cdot v$ at the point $(\nabla F(v),-2F(v))$ of $\Gamma$, for general $v$, where $\Hess F(v)$ is invertible, and so for all $v$. For $a=0$ the point $(\Theta,C)=(\nabla F(z),2F(z))$ is the one
with $v=-z$. So in the expansion of $G(\Theta,C)$ in powers of $a$ the constant term vanishes, the linear term
$-\langle\zeta,\partial_{\theta}G\rangle-\langle\zeta,z\rangle\,\partial_{c}G$ vanishes, and the coefficient of $a^{2}$ is $-\beta\,\partial_{c}G(\nabla F(z),2F(z))$ plus
terms without $\beta$. It is not zero, because $G$ is irreducible and involves $c$, so that $\partial_{c}G$ does not vanish identically on $\Gamma$.
\end{proof}

\begin{proof}[Proof of Theorem~\ref{thm:invariants}, second part]
The set $\{(\nabla F(v),-2F(v))\}$ contains a dense open subset of $\Gamma$. So by Lemma~\ref{lem:fibres}, for general $\theta$
the roots of $G(\theta,\cdot)$ are the $2\delta$ distinct numbers $\pm2F(v_{j})$, so that $c^{2}/4$
runs through the values of $f_{*}$ at $\theta$. As $G$ is irreducible and even in $c$, we have
\[
G(\theta,c)=\Phi(\theta,c^{2}/4)\quad\text{up to a scalar,}
\]
since both sides are primitive polynomials over $\CC[W^{*}]$ with the same simple roots in $c$. So the leading term of $G$ in $c$ is a multiple of
$\Phi_{\delta}(\theta)\,c^{2\delta}$, of weight $e=2\varepsilon+6\delta$, and $\codeg X_{F}=e-2=6\delta-2+2\varepsilon$.
\end{proof}

\subsection{Codegree bounds and examples}
\label{sec:bounds}

\begin{proof}[Proof of Corollary~\ref{cor:bound}]
Let $F$ be the cubic form of $X$ at a general point. Since $X^{*}$ is a hypersurface, $\Hess F\ne0$ \cite[Lemma~2.2]{YeCQ}, and
$\codeg X\ge\codeg X_{F}\ge6\delta-2$ by \cite[Prop.~3.3]{YeCQ} and Theorem~\ref{thm:invariants}. If $X$ is smooth, then $4\adp(X)\ge\codeg X$ by
\cite[Theorem~2]{YeCQ}.
\end{proof}

\begin{remark}[Examples]
\label{rem:examples}
(1) $X_{F}$ has one apparent double point if and only if $F$ is homaloidal. For $F=x_{1}(x_{1}x_{3}+x_{2}^{2})$, a conic with a tangent line,
\[
f_{*}=\frac{(4\vartheta_{1}\vartheta_{3}+\vartheta_{2}^{2})^{2}}{64\,\vartheta_{3}}
\]
(see \cite[Ex.~5]{Dol00}, up to the constant), so $\delta=\varepsilon=1$: the threefold $X_{F}\subset\PP^{7}$ is a singular
Legendrian variety with one apparent double point and codegree six. So for singular Legendrian varieties one apparent double point does not imply
codegree four, as it does for smooth ones.

(2) For $F=x_{1}^{3}+x_{2}^{3}$, $\delta=2$ and $\varepsilon=0$, so $\adp(X_{F})=2$ and $\codeg X_{F}=10>8$. The surface $X_{F}$ is not
normal: the function $g=x_{1}x_{2}/F$ satisfies $9g^{2}=\theta_{1}\theta_{2}$, so it is integral over the ring $R_{F}$ of \eqref{eq:RF}, but it does not belong to $R_{F}$,
whose part of weight one is spanned by $\theta_{1}$ and $\theta_{2}$. If the cubic
hypersurface $\{F=0\}\subset\PP^{n-1}$ is smooth, then $[\nabla F]$ is a finite morphism, $\delta=2^{n-1}$ and $\varepsilon=0$ (Remark~\ref{rem:integral}), and
$\codeg X_{F}=3\cdot2^{n}-2$.
\end{remark}

\begin{remark}
\label{rem:integral}
If the partial derivatives of $F$ have no common zero in $\PP(W)$, then $\nabla F\colon W\to W^{*}$ is finite, so $\CC[W]$ is integral over $\CC[W^{*}]$, and so is $f_{*}$, whose values are
the $F(v_{j})^{2}$. In general $\varepsilon=0$ if $1/F$ is integral over $\CC[\theta_{1},\dots,\theta_{n}]$, since $1/F=f_{*}(\theta)$.
\end{remark}

\begin{remark}[Lines and the base locus of the polar system]
\label{rem:lines}
Let $\Sigma=\{\nabla F=0\}\subset\PP(W)$ be the base locus of the polar system, the system of quadrics spanned by the $\partial_{i}F$. It is the singular locus of the cubic
hypersurface $\{F=0\}$, and we regard it as a set. Let $F$ be the cubic form of a
Legendrian variety $X$ at a general point $p$. The quadrics $\partial_{i}F$ span the second fundamental form of $X$ at $p$, and $\Sigma$ is the set of tangent
directions of the lines of $X$ through $p$ \cite[Thm.~16]{LM07}; the proof is local, and needs neither that $X$ is smooth nor that $\Hess F\ne0$. For $X=X_{F}$ this is clear: the line through $p$ with direction $x\in W$ lies in $X_{F}$ if
and only if $\nabla F(x)=0$.

These lines lower the degree of the polar map: $\delta\le2^{n-1}$, with equality if and only if $\Sigma=\emptyset$. Indeed, $n-1$ general quadrics of the polar system
meet in $\delta$ points outside $\Sigma$, and in $\Sigma$. So if $\Sigma\ne\emptyset$ their intersection has at least $\delta+1$ irreducible components, and
$\delta+1\le2^{n-1}$ by B\'ezout's theorem \cite[Thm.~12.3]{Ful98}. If the singularities of $\{F=0\}$ are $k$ ordinary double points, then $\delta=2^{n-1}-k$, as one
sees by blowing them up. For the Segre cubic, ten lines of $X_{F}$ pass through a general point, and $\delta=16-10=6$.
\end{remark}

\begin{proof}[Proof of Theorem~\ref{thm:lines}]
Let $F$ be the cubic form of $X$ at a general point. By Remark~\ref{rem:lines}, $\Sigma=\emptyset$. So $\nabla F\colon W\to W^{*}$ is finite (Remark~\ref{rem:integral}),
hence dominant, and $\Hess F\ne0$; by \cite[Lemma~2.2]{YeCQ}, $X^{*}$ is a hypersurface. Moreover $\delta=2^{n-1}$. Apply Corollary~\ref{cor:bound}; for $n\ge2$ the
integer $3\cdot2^{n-1}-1$ is odd.
\end{proof}

The first bound of Theorem~\ref{thm:lines} is attained by $X_{F}$ when $\{F=0\}$ is smooth (Remark~\ref{rem:examples}(2)). Let $X$ be a smooth, irreducible Legendrian surface, not a
plane. If $X$ is covered by lines, it is $\PP^{1}\times\PP^{1}$ embedded by $\OO(1,2)$ \cite[Prop.~8]{LM07}; the numerical argument given there also allows the scroll
$S(1,3)$, which is Legendrian for no symplectic form \cite[Remark~4.9(2)]{YeCQ}. Otherwise $\codeg X\ge10$. In fact $\codeg X\ge12$, because for Legendrian
surfaces $\codeg X=3c_{2}-c_{1}^{2}$ \cite[Prop.~18]{LM07}, which is equal to $4(c_{2}-3\chi(\OO_{X}))$ by Noether's formula. The del Pezzo surface of degree six, projected from $\PP^{6}$ to
$\PP^{5}$, is Legendrian \cite[Ex.~3.4]{Buc07}; it has codegree $12$ and three apparent double points, so for $n=2$ the second bound is attained.

\section{Smoothness of \texorpdfstring{$X_{F}$}{X\_F} and Severi varieties}
\label{sec:smooth}

\begin{proposition}
\label{prop:pinf}
Let $F$ be a cubic form with $\Hess F\ne0$. If $X_{F}$ is smooth at $p_{\infty}$, then $f_{*}$ is a cubic form.
\end{proposition}

This is the case of cubic forms of a result of Ding and Luo \cite[Prop.~2.9, Remark~3.7]{DL24}. In the Legendrian setting there is a short proof.

\begin{proof}
Put $U_{0}=\CC e_{a}\oplus W$ and $U_{\infty}=\CC e_{\beta}\oplus W^{*}$. We first show that $\hat T_{p_{\infty}}\hat X_{F}=U_{\infty}$. Choose $x_{0}$ with
$F(x_{0})\ne0$ and $\det\Hess F(x_{0})\ne0$, and let $L$ be the embedded tangent space of $X_{F}$ at $\jmath_{F}(x_{0})$, the span of
$\hat\jmath_{F}(x_{0})$ and the vectors $(0,v,\Hess F(x_{0})v,-\langle\nabla F(x_{0}),v\rangle)$, $v\in W$. If $b\,\hat\jmath_{F}(x_{0})$ plus the vector
given by $v$ lies in $U_{0}$, then $\Hess F(x_{0})v=-b\nabla F(x_{0})=-\frac b2\Hess F(x_{0})x_{0}$, so $v=-\frac b2x_{0}$, and
$0=bF(x_{0})+\langle\nabla F(x_{0}),v\rangle=bF(x_{0})-\frac{3b}2F(x_{0})$ gives $b=0$ and $v=0$. So $L\cap U_{0}=0$, and $L$ is the graph of a linear map
$U_{\infty}\to U_{0}$. The embedded tangent space at $\jmath_{F}(\lambda x_{0})$ is $g_{1/\lambda}L$, where $g_{1/\lambda}=\mathrm{diag}(1,\lambda,\lambda^{2},\lambda^{3})$
has weights at most one on $U_{0}$ and at least two on $U_{\infty}$. So $g_{1/\lambda}L\to U_{\infty}$ as $\lambda\to\infty$, while
$\jmath_{F}(\lambda x_{0})\to p_{\infty}$. As $X_{F}$ is smooth at $p_{\infty}$, its embedded tangent space there is this limit.

Hence $JX_{F}$ is a Legendrian variety, smooth at $p=Jp_{\infty}$, with embedded tangent space $JU_{\infty}=U_{0}$. Near $p$ it is the $1$-graph of a
holomorphic function $h$ vanishing to order three at $0$. Since $Jg_{t}J^{-1}=t^{-3}g_{t}^{-1}$, $JX_{F}$ is stable under the dilations $g_{t}$, which
replace $h$ by $t^{-3}h(tx)$. So $h(tx)=t^{3}h(x)$ for $x$ near $0$ and $|t|\le1$, and $h$ is a cubic form. Therefore $JX_{F}=X_{h}$, and \eqref{eq:J} gives
$(1,\theta,-x/F,1/F)=\hat\jmath_{h}(\theta)=(1,\theta,\nabla h(\theta),-h(\theta))$ with $\theta=\nabla F(x)/F(x)$. So $h(\theta)=-1/F(x)$, that is,
$f_{*}=-h$.
\end{proof}

\begin{lemma}[Etingof--Kazhdan--Polishchuk, Chaput--Sabatino]
\label{lem:EKP}
Let $F$ be a cubic form on $\CC^{n}$ with $\Hess F\ne0$ such that $f_{*}$ is a cubic form. Up to a linear change of variables and a scalar, $F$ is one of:
$x^{3}$ for $n=1$; $x_{1}q(x_{2},\dots,x_{n})$ for $n\ge2$, with $q$ a nondegenerate quadratic form; or the norm of one of the four Jordan algebras
$J_{3}(\mathbb A)$ of Hermitian $3\times3$ matrices over the complex composition algebras, for $n=6,9,15,27$.
\end{lemma}

These forms are what we call the norms of the semisimple cubic Jordan algebras; $x^{3}$ and $x_{1}x_{2}^{2}$ are the cubic norms of $\CC$ and
$\CC\oplus\CC$ in this sense. They are the cubic forms of the subadjoint varieties \cite[Cor.~26]{LM07}, \cite[Prop.~3.1]{Hwa24}.

\begin{proof}
For $n=1$ there is nothing to prove. Let $n\ge2$. For irreducible $F$, Chaput and Sabatino show that the singular locus of $\{F=0\}$ is one of the four
Severi varieties and $\{F=0\}$ its secant variety, so $F$ is the norm of $J_{3}(\mathbb A)$ \cite[Thm.~2, Cor.~4]{CS}. Let $F$ be reducible. Choose
coordinates with $F=x_{1}(\alpha x_{1}^{2}+2x_{1}\mu(v)+q(v))$, $v=(x_{2},\dots,x_{n})$, with $\mu$ linear and $q$ quadratic.

If $\mu$ vanishes on the radical of $q$, completing the square gives $F=x_{1}(\alpha'x_{1}^{2}+q(v))$, and $q$ is nondegenerate because $F$ is not a
cone. If $\alpha'\ne0$, scale to $F=x_{1}(x_{1}^{2}+q(v))$ with $q=\sum v_{i}^{2}$. Then $\nabla F=(3x_{1}^{2}+q(v),2x_{1}v)$ takes the same value at
$(x_{1},v)$ and at $(x_{1}',x_{1}v/x_{1}')$ with $3x_{1}'^{2}=q(v)$, which in general is not $\pm(x_{1},v)$. So $\delta\ge2$, and $f_{*}$ is not a cubic
form. Hence $\alpha'=0$ and $F=x_{1}q(v)$.

Otherwise choose $r$ in the radical of $q$ with $\mu(r)=1$ and write $v=wr+v'$ with $v'\in\ker\mu$. Then $F=x_{1}(\alpha x_{1}^{2}+2x_{1}w+q'(v'))$ with
$q'=q|_{\ker\mu}$, and replacing $w$ by $w-\alpha x_{1}/2$ we may take $\alpha=0$. Again $q'$ is nondegenerate. If $\ker\mu=0$, then $n=2$ and
$F=2x_{1}^{2}w$ is in the list. If not, take $q'=\sum v_{i}'^{2}$; eliminating $x_{1},w,v'$ from $\vartheta_{w}=2x_{1}^{2}$, $\vartheta_{v'}=2x_{1}v'$,
$\vartheta_{x_{1}}=4x_{1}w+q'(v')$ gives
\[
f_{*}(\vartheta)=F^{2}=\frac{\big(2\vartheta_{w}\vartheta_{x_{1}}+q'(\vartheta_{v'})\big)^{2}}{32\,\vartheta_{w}},
\]
which is not a polynomial.
\end{proof}

\begin{proof}[Proof of Corollary~\ref{cor:tfae}]
By Theorem~\ref{thm:invariants}, (1) says that $6\delta-2+2\varepsilon\le4\delta$, that is, $\delta+\varepsilon\le1$, and (2) says that
$3\delta+\varepsilon=3$. As $\delta\ge1$, both mean $\delta=1$ and $\varepsilon=0$, which is (3). (3)$\Rightarrow$(4) is Lemma~\ref{lem:EKP}.
(4)$\Rightarrow$(5): for the norm $N$ of a semisimple cubic Jordan algebra, $X_{N}$ is the twisted cubic over the algebra, which is the subadjoint
variety \cite[Prop.~4.4]{Muk98}, \cite[\S1.1]{YeCQ}. (5)$\Rightarrow$(6), since subadjoint varieties are homogeneous, and (6)$\Rightarrow$(7) is clear.
(7)$\Rightarrow$(3) is Proposition~\ref{prop:pinf}.
\end{proof}

\begin{remark}[Comments on the literature]
\label{rem:literature}
(1) Landsberg and Manivel show that if $X_{F}$ is smooth then $F$ is homaloidal \cite[Prop.~25]{LM07}, and then apply the theorem of \cite{EKP}, which
concerns cubic forms whose transform $f_{*}$ is a cubic form. A homaloidal cubic need not have this property (Remark~\ref{rem:examples}(1)); that $f_{*}$
is a cubic form when $X_{F}$ is smooth is \cite[Prop.~2.9]{DL24}, or Proposition~\ref{prop:pinf}. Hwang and Manivel use \cite[Cor.~26]{LM07} in their
criterion for the existence of a smooth contact compactification of the quasi-homogeneous contact manifold attached to a cubic form
\cite[Prop.~6]{HM10}.

(2) Lemma~\ref{lem:EKP} is \cite[Thm.~3.10]{EKP}; the revised arXiv version of \cite{EKP} refers to \cite{CS} for a complete proof. For $n\ge4$ another
proof is due to Pirio and Russo \cite[Cor.~5.9]{PR}. The statement also follows from the classification of Legendrian varieties of codegree four
\cite[Remark~4.8]{YeCQ}, and from Proposition~\ref{prop:homog} below: irreducible homogeneous Legendrian varieties other than linear spaces are subadjoint \cite[Thm.~5.11]{Buc06}, and $F$
is the cubic form of $X_{F}$.

(3) Dolgachev restates the theorem as \cite[Thm.~3]{Dol00}, with the list \cite[\S1, Ex.~2]{Dol00}, which consists of $x_{0}x_{1}x_{2}$ and the four Severi
cubics. Among reduced forms, the forms $x_{1}q(v)$ with $n\ge4$ should be added to it. They also show that the divisibility in \cite[Cor.~1]{Dol00} can fail for reducible $F$: for
$F=x_{1}(x_{2}^{2}+x_{3}^{2}+x_{4}^{2})$ the transform $f_{*}=\frac14\vartheta_{1}(\vartheta_{2}^{2}+\vartheta_{3}^{2}+\vartheta_{4}^{2})$ is a reduced
polynomial, but $3$ does not divide $2\cdot4$.
\end{remark}

The next proposition shows directly, without Lemma~\ref{lem:EKP}, that $X_{F}$ is smooth and homogeneous when $f_{*}$ is a cubic form.

\begin{proposition}
\label{prop:homog}
Let $F$ be a cubic form with $\Hess F\ne0$ such that $f_{*}$ is a cubic form. Then $X_{F}$ is smooth, and it is homogeneous under a group of linear
automorphisms that preserve $\omega$ up to scalars.
\end{proposition}

\begin{proof}
Differentiating $f_{*}(\nabla F)=F^{2}$ gives
\[
\Hess F(x)\,\nabla f_{*}(\nabla F(x))=2F(x)\nabla F(x)=F(x)\Hess F(x)x ,
\]
so $\nabla f_{*}(\nabla F(x))=F(x)x$.
With $\theta=\nabla F(x)/F(x)$ this says that $f_{*}(\theta)=1/F(x)$ and $\nabla f_{*}(\theta)=x/F(x)$, and so
\begin{equation}
\label{eq:graph}
[1:x:\nabla F(x):-F(x)]=[f_{*}(\theta):\nabla f_{*}(\theta):\theta:-1].
\end{equation}
The right-hand side is defined for all $\theta\in W^{*}$, because $f_{*}$ is a polynomial, and the points $\theta=\nabla F(x)/F(x)$ are dense in $W^{*}$. So
$X_{F}\cap\{\beta\ne0\}$ is the graph of a polynomial map on $W^{*}$, which is closed in $\{\beta\ne0\}$. Hence $X_{F}$ is smooth at $p_{\infty}$, the point $\theta=0$, and it is smooth by Lemma~\ref{lem:pinf}.

By \eqref{eq:graph}, $JX_{F}=X_{-f_{*}}$. So $X_{F}$ is also stable under the symplectic maps $J^{-1}T'_{\theta}J$, where $T'_{\theta}$, $\theta\in W^{*}$, are the
translations of $X_{-f_{*}}$, and these maps carry $p_{\infty}$ to all points of $X_{F}\cap\{\beta\ne0\}$. Let $\mathcal G$ be the group generated by them, the
dilations $g_{t}$ and the translations $T_{w}$. By Lemma~\ref{lem:pinf} the closure of every $\mathcal G$-orbit in $X_{F}$ contains $p_{\infty}$. So every orbit meets
the neighbourhood $X_{F}\cap\{\beta\ne0\}$ of $p_{\infty}$, and is therefore the orbit of $p_{\infty}$.
\end{proof}

\begin{remark}[The work of Ding and Luo]
\label{rem:DL}
(1) \emph{Their results.} For a homogeneous polynomial $P$ on $W$, Ding and Luo \cite{DL24} study the variety $M_{P}$, the closure of the image of $W$ under
the map whose coordinates are $1$, the linear coordinates, and bases of the spaces of partial derivatives of $P$ of each degree from two to $\deg P$. For a cubic
form $F$ with $\Hess F\ne0$ this is $X_{F}$, up to the sign of the last coordinate, and their terminal point is $p_{\infty}$. They prove that if $M_{P}$ is
smooth, then the multiplicative Legendre transform of $P$ is a polynomial \cite[Prop.~2.9]{DL24}, and $M_{P}$ is homogeneous
\cite[Prop.~4.3, Remark~4.7]{DL24}. For reduced $P$ they find that $M_{P}$ is a product of Hermitian symmetric spaces $\mathrm{Gr}(k,2k)$,
$\mathbb S_{k}$ with $k$ even, $\mathrm{LG}(k,2k)$, $Q^{k}$ and $E_{7}/P_{7}$, embedded by $\mathcal O(1,\dots,1)$ \cite[Thm.~1.10]{DL24}.
Proposition~\ref{prop:pinf} is the first of these statements for cubic forms. The second part of the proof of Proposition~\ref{prop:homog} is their argument
for the second statement; for cubic forms it does not need the theorem of Ein and Niu on fundamental forms that they use.

(2) \emph{Smooth $X_{F}$ and general $X_{F}$.} In these results smoothness is the hypothesis, and it is a strong one. By Corollary~\ref{cor:tfae}, $X_{F}$ is smooth
only for the forms of Lemma~\ref{lem:EKP}. For all other $F$ it is singular at $p_{\infty}$, and Theorem~\ref{thm:invariants} leaves two cases: either
$\delta=1$ and $f_{*}$ is a rational function but not a polynomial, and $\codeg X_{F}=4+2\varepsilon\ge6$, as in Remark~\ref{rem:examples}(1); or
$\delta\ge2$ and $f_{*}$ is multivalued, and $\codeg X_{F}\ge10$, as for the Segre cubic. Nor does $X_{F}$ inherit smoothness from $X$. Let $X$ be a
smooth, irreducible Legendrian variety of dimension $n\ge2$, not a linear space, and $F$ its cubic form at a general point. If $X_{F}$ is smooth, then $X$
is a subadjoint variety, by Corollary~\ref{cor:tfae} and Hwang's recognition theorem \cite[Thm.~1.2]{Hwa24}. So $X_{F}$ is singular for every other $X$.

(3) \emph{Where smoothness enters here.} So the results of \cite{DL24} do not by themselves show that $X_{F}$ is smooth for a given smooth $X$; by (2), for
$n\ge2$ this is already equivalent to $X$ being subadjoint. For example, let $X$ be the variety of minimal rational tangents at a general point of a contact Fano
manifold $Z$ as in \cite[Cor.~6.4(2)]{YeCQ}, irreducible, not a linear space and of dimension at least two. Then $X$ is smooth, but $X_{F}$ is smooth if and only if
$Z$ is homogeneous. The starting point is instead the codegree. If $\codeg X=4$, then $\codeg X_{F}=4$, so $f_{*}$ is a cubic form by
Theorem~\ref{thm:invariants}, and now Proposition~\ref{prop:homog} shows that $X_{F}$ is smooth; this is the converse of \cite[Prop.~2.9]{DL24} for cubic
forms. From this point on, the homogeneity of smooth $X_{F}$ can replace Lemma~\ref{lem:EKP} in the identification of $F$. The step from $F$ to $X$
is a separate one (Section~\ref{sec:second}).
\end{remark}

Finally we prove Theorem~\ref{thm:severi}. The secant varieties of the Severi varieties are the cubic hypersurfaces defined by the norms of the algebras
$J_{3}(\mathbb A)$ \cite[Ch.~IV]{Zak93}.

\begin{proof}[Proof of Theorem~\ref{thm:severi}]
If $n=1$, none of the three holds. Let $n\ge2$ and $F=F_{p}$. By \cite[Thm.~16]{LM07} the set in (2) is $\Sigma=\operatorname{Sing}\{F=0\}$.

(1)$\Rightarrow$(2). By semicontinuity \cite[Prop.~3.3]{YeCQ} and Theorem~\ref{thm:invariants}, $\codeg X_{F}=4$, so $f_{*}$ is a cubic form, and $\Sigma$ is a Severi
variety \cite[Cor.~4]{CS}. (2)$\Rightarrow$(3). A line through two points of $\Sigma$ meets $\{F=0\}$ with multiplicity at least four, so it lies in $\{F=0\}$. Hence
$\{F=0\}$ contains the secant variety of $\Sigma$, an irreducible cubic hypersurface, and is equal to it. So $F$ is the norm of $J_{3}(\mathbb A)$, up to a scalar, and (3) follows
from Hwang's recognition theorem \cite[Thm.~1.2]{Hwa24}. (3)$\Rightarrow$(1). Subadjoint varieties have codegree four, and the cubic forms of these four are the
norms of the algebras $J_{3}(\mathbb A)$ \cite[Prop.~3.1]{Hwa24}.
\end{proof}

\begin{remark}
\label{rem:severi}
(1) In the case of Theorem~\ref{thm:severi} the polar map is the quadro-quadric Cremona transformation of Ein and Shepherd-Barron \cite{ESB89}, given by the quadrics through the Severi variety
$\Sigma$. Its inverse is $[\nabla f_{*}]$, with base locus a second Severi variety $\Sigma_{*}\subset\PP(W^{*})$; and $\Sigma_{*}$ is the dual variety of $\{F=0\}$, while
$\{f_{*}=0\}$ is the dual variety of $\Sigma$ \cite[Ch.~IV]{Zak93}. If $\codeg X=4$ and $F$ is reducible, then $X$ is the twisted cubic or $\PP^{1}\times Q^{n-1}$, $n\ge2$;
in the second case $\Sigma$ is a point if $n=2$, and the disjoint union of a point and a quadric $Q^{n-3}$ if $n\ge3$.

(2) Theorem~\ref{thm:severi} says
what a proof of the LeBrun--Salamon conjecture through Severi varieties, as suggested in \cite[\S3]{LM07}, would have to show for the variety of minimal rational
tangents $X$ of Remark~\ref{rem:DL}(3), when $F$ is irreducible: that the lines of $X$ through a
general point form a Severi variety, or equivalently that $\codeg X=4$. For any smooth $X$ as in the theorem these lines form a smooth variety, possibly empty or
reducible \cite[Prop.~2.7]{Hwa24}. Among the irreducible cubic hypersurfaces with nonzero Hessian and smooth singular locus, Fu, Jeong and Zak characterize the secant
varieties of the Severi varieties by the existence of a nonzero prolongation of their Lie algebra of infinitesimal linear automorphisms \cite{FJZ}.
\end{remark}

\section{Example: the Segre cubic}
\label{sec:segre}

Let $W=\{x\in\CC^{6}:\sum x_{i}=0\}$, so that $W^{*}=\CC^{6}/\CC(1,\dots,1)$, and let $F=\sum_{i=0}^{5}x_{i}^{3}$ on $W$. Then
$\nabla F(x)=3(x_{0}^{2},\dots,x_{5}^{2})$ modulo $(1,\dots,1)$. The cubic threefold $\{F=0\}\subset\PP(W)=\PP^{4}$ is the Segre cubic. Its singular
points are the ten points $\nu_{1},\dots,\nu_{10}$ obtained from $(1,1,1,-1,-1,-1)$ by permutations, and they are ordinary double points.

\begin{proof}[Proof of Theorem~\ref{thm:segre}]
\emph{The polar map and the section ring $S$.} Let $\sigma\colon B\to\PP^{4}$ be the blow-up of the ten points, with exceptional divisor $E$, and let $M=\sigma^{*}\OO(2)(-E)$.
At an ordinary double point the partial derivatives of $F$ generate the maximal ideal, so they generate the line bundle $M$ and define a morphism
$\varphi\colon B\to\PP(W^{*})=\PP^{4}$ with $\varphi^{*}\OO(1)=M$, which is the polar map. As $M^{4}=2^{4}-10=6$ is positive, $\varphi$ is surjective and
generically finite, of degree $\delta=6$. In particular $\Hess F\ne0$. Consider the graded ring
\[
S=\bigoplus_{k\ge0}S_{k},\qquad S_{k}=H^{0}(B,kM)=\Big\{\frac{P}{F^{k}}:\ P\in\CC[W]_{2k},\ \operatorname{mult}_{\nu_{i}}P\ge k\ \forall i\Big\}.
\]
It is normal, being the section ring of a line bundle on a smooth variety, and it is a finite module, of rank $\delta=6$, over the polynomial ring
$\CC[\theta]=\CC[\theta_{1},\dots,\theta_{5}]$ generated by the partial derivatives of $F$ divided by $F$, since $S_{k}=H^{0}(\PP^{4},\varphi_{*}\OO_{B}(k))$ and
$\varphi_{*}\OO_{B}$ is coherent of rank six. The functions
$s_{i}=x_{i}F/F^{2}$, for coordinates $x_{1},\dots,x_{5}$ on $W$, belong to $S_{2}$, as $F$ vanishes to order two at the $\nu_{i}$. So $R_{F}\subset S$, where $R_{F}=\CC[\theta,s]$ is the ring
\eqref{eq:RF}. We show that $R_{F}=S$; more precisely, that
\begin{equation}
\label{eq:free}
S=N:=\CC[\theta]\oplus\bigoplus_{i=1}^{5}\CC[\theta]\,s_{i}.
\end{equation}

\emph{The sum $N$ is direct.} We show that $1,s_{1},\dots,s_{5}$ are linearly independent over $\CC(\theta)$. If $\nabla F(v)=\vartheta$ and $F(v)\ne0$, then
$x=v/F(v)$ satisfies $\nabla F(x)/F(x)=\vartheta$, and there $s=x/F(x)=F(v)v$. So it is enough to find one $\vartheta$ with $2\delta=12$ distinct preimages
$\pm v_{0},\dots,\pm v_{5}$ under $\nabla F$, with $F(v_{j})\ne0$ and $\det\Hess F(v_{j})\ne0$, for which the six points $F(v_{j})v_{j}\in W$ are affinely
independent. Indeed, the $v_{j}$ then extend to holomorphic functions near $\vartheta$, and the determinant of the matrix with rows $(1,F(v_{j})v_{j})$ is
nonzero also for general $\vartheta$. Take $\vartheta=3(1,0,0,0,0,0)$. The equations are $x_{0}^{2}=1+\mu$
and $x_{i}^{2}=\mu$ for $i\ge1$, with $\sum x_{i}=0$. Here $\mu\ne0$, and writing $x_{i}=\epsilon_{i}m$ with $\epsilon_{i}=\pm1$ for $i\ge1$ gives
$x_{0}=-m\sum\epsilon_{i}$ and $m^{2}\big((\sum\epsilon_{i})^{2}-1\big)=1$. So $\sum\epsilon_{i}=\pm5$ or $\pm3$, and up to sign the solutions are
\[
v_{0}=\tfrac1{\sqrt{24}}(-5,1,1,1,1,1),\qquad v_{k}=\tfrac1{\sqrt8}(-3,1,\dots,-1,\dots,1)\quad(k=1,\dots,5),
\]
with the entry $-1$ in position $k$. On $W$, $\det\Hess F(x)$ is a nonzero multiple of $\big(\prod x_{i}\big)\sum1/x_{i}$, which does not vanish at these points,
as $\sum1/x_{i}$ is proportional to $-\frac15+5$ and to $-\frac13+3$. One finds
\[
F(v_{0})v_{0}=-\tfrac5{24}(-5,1,1,1,1,1),\qquad F(v_{k})v_{k}=-\tfrac38(-3,1,\dots,-1,\dots,1).
\]
The last five vectors are linearly independent, and their sum is $\frac{27}5F(v_{0})v_{0}$. So the only linear relation among the six vectors, up to a
scalar, has coefficient sum $5-\frac{27}5\ne0$, and the six points are affinely independent.

\emph{Comparison of Hilbert functions.} The free module $N$ has generators of weights $0,2,2,2,2,2$, so $\dim N_{k}=\binom{k+4}4+5\binom{k+2}4$. On the
other side, $H^{i}(B,kM)=H^{i}(\PP^{4},\mathcal I_{k}(2k))$ for $k\ge0$, where $\mathcal I_{k}$ is the ideal sheaf of the union of the $k$-fold points at the
$\nu_{i}$, of length $10\binom{k+3}4$. These groups vanish for $i\ge2$, so
\[
\dim S_{k}-h^{1}(B,kM)=\binom{2k+4}4-10\binom{k+3}4=\binom{k+4}4+5\binom{k+2}4=\dim N_{k} ;
\]
the middle equality holds because both sides are polynomials of degree four in $k$ with the values $1,5,20,60,145$ at $k=0,1,2,3,4$. So
$\dim(S/N)_{k}=h^{1}(B,kM)$.

\emph{The equality $R_{F}=S$.} Let $\psi\colon B\to B'=\operatorname{Proj}S$ be the birational part of the Stein factorization of $\varphi$. Let $\OO_{B'}(1)$ be the pullback of $\OO_{\PP^{4}}(1)$ to $B'$; it is ample, and $\psi^{*}\OO_{B'}(1)=M$. As $B'$ is normal of dimension four,
$R^{1}\psi_{*}\OO_{B}$ is supported in dimension at most two, and for $k\gg0$ the Leray spectral sequence and Serre vanishing give
$h^{1}(B,kM)=h^{0}(B',R^{1}\psi_{*}\OO_{B}(k))=O(k^{2})$. So the support of the $\CC[\theta]$-module $S/N$ has dimension at most three, that is, codimension
at least two in $\CC^{5}$. So $S_{\mathfrak p}=N_{\mathfrak p}$ for every prime ideal $\mathfrak p$ of height one in $\CC[\theta]$. As $S$ is torsion-free and
$N$ is free over the normal ring $\CC[\theta]$, we get $S\subset\bigcap_{\mathfrak p}S_{\mathfrak p}=\bigcap_{\mathfrak p}N_{\mathfrak p}=N$, which is \eqref{eq:free}.

As $N\subset R_{F}\subset S$, we have $R_{F}=S$, and $X_{F}\cap\{\beta\ne0\}=\operatorname{Spec}S$.

\emph{Rational singularities.} By \eqref{eq:free} and the comparison of Hilbert functions, $h^{1}(B,kM)=\dim(S/N)_{k}=0$, so $H^{i}(B,kM)=0$ for all $i>0$ and
$k\ge0$. Let $Y$ be the total space of the line bundle $M^{-1}$ on $B$. It is smooth, and $H^{i}(Y,\OO_{Y})=\bigoplus_{k\ge0}H^{i}(B,kM)$ is $S$ for $i=0$ and zero
for $i>0$. Let $\pi\colon Y\to\operatorname{Spec}S$ be the canonical morphism. Since $\theta_{1},\dots,\theta_{5}$ generate $M$, they embed $Y$ as a closed subvariety
of $B\times\CC^{5}$; so $Y$ is proper over $\CC^{5}$, and $\pi$ is proper, since $\operatorname{Spec}S$ is separated over $\CC^{5}$. It is birational, because $\psi$ is: the function fields of $Y$ and of $\operatorname{Spec}S$
are generated by $\theta_{1}$ over those of $B$ and $B'$. So $\pi$ is a resolution with $\pi_{*}\OO_{Y}=\OO_{\operatorname{Spec}S}$ and $R^{i}\pi_{*}\OO_{Y}=0$ for $i>0$.
Hence $\operatorname{Spec}S$ has rational singularities, and by Lemma~\ref{lem:pinf} so does $X_{F}$.

\emph{Apparent double points and codegree.} By
Theorem~\ref{thm:invariants}, $\adp(X_{F})=6$. As $1/F=\frac13\sum\theta_{i}s_{i}$ lies in $S$, it is integral over $\CC[\theta]$, so $\varepsilon=0$
(Remark~\ref{rem:integral}) and $\codeg X_{F}=6\cdot6-2=34$. By Corollary~\ref{cor:tfae}, $X_{F}$ is singular.
\end{proof}

As a check, we computed the dimensions of the graded pieces of $R_{F}$ in weights $1,\dots,5$, modulo the prime $2^{31}-19$. They are
$5,20,60,145,301$, the coefficients of $(1+5t^{2})/(1-t)^{5}$. We also counted directly, modulo the prime $32003$, the secant lines of $X_{F}$ through a random
point and the tangent hyperplanes in a random pencil, for several cubic forms with $n\le4$ and for the Segre cubic. The results agree with
Theorem~\ref{thm:invariants}; for the Segre cubic they are $6$ and $34$.

\section{Proof of Theorem \texorpdfstring{\ref{thm:main}}{1.7}}
\label{sec:second}

\begin{proof}
Subadjoint varieties have codegree four, by Corollary~\ref{cor:tfae}. Let $X$ be smooth, irreducible and Legendrian, not a linear space. Then $X$ is
linearly nondegenerate and $X^{*}$ is a hypersurface \cite[Prop.~17]{LM07}, \cite[Prop.~2.5]{Hwa24}, \cite[Lemma~2.2]{YeCQ}. If $n=1$, $X\subset\PP^{3}$ is
a smooth nondegenerate curve, of degree $r\ge3$ and genus $g$, and $\codeg X=2r+2g-2\ge4$, with equality only for the twisted cubic.

Let $n\ge2$, let $p\in X$ be a general point and let $F=F_{p}$ be the cubic form of $X$ at $p$. Then $\Hess F\ne0$ \cite[Prop.~2.7(i)]{Hwa24}, and
\[
\codeg X\ \ge\ \codeg X_{F}\ =\ 6\delta-2+2\varepsilon\ \ge\ 4
\]
by the semicontinuity of the codegree \cite[Prop.~3.3]{YeCQ} and Theorem~\ref{thm:invariants}. If $\codeg X=4$, then $\codeg X_{F}=4$, and by
Corollary~\ref{cor:tfae} $F$ is the cubic form of a subadjoint variety. By Hwang's recognition theorem, a smooth Legendrian variety of dimension at least
two whose third fundamental form at a general point is that of a subadjoint variety is that subadjoint variety \cite[Thm.~1.2]{Hwa24}; for $n=2$ its proof uses \cite[Prop.~8]{LM07}, see the end of
Section~\ref{sec:invariants}.
\end{proof}

Smoothness of $X$ is used at the beginning and in the last step. The proof in \cite{YeCQ} avoids both the classification of cubic forms and the
recognition theorem. The idea of proving the theorem through the cubic form goes back to the author's unpublished manuscript \cite{Ye93c}, which shows
that the third fundamental form of a Legendrian variety is a cubic form whose partial derivatives span the second fundamental form, and tries to reach
the Severi varieties through the quadro-quadric Cremona transformations of Ein and Shepherd-Barron \cite{ESB89} (Remark~\ref{rem:severi}(1)). What was missing there was that
the polar map is birational, with inverse given by the partial derivatives of a cubic form. Codegree four supplies this: it forces $\delta=1$ and
$\varepsilon=0$, so $f_{*}$ is a cubic form, and $[\nabla f_{*}]$ is the inverse of $[\nabla F]$ (proof of Proposition~\ref{prop:homog}).

\end{document}